\documentclass[11pt,a4paper]{amsart}
\usepackage[T1]{fontenc}
\usepackage{lmodern,mathtools,amssymb,amsthm}
\usepackage[margin=29mm]{geometry}
\usepackage{microtype}
\usepackage{tikz}

\usepackage[hidelinks]{hyperref}
\allowdisplaybreaks[2]
\numberwithin{equation}{section}
\newtheorem{theorem}{Theorem}[section]

\newtheorem{lemma}[theorem]{Lemma}
\newtheorem{corollary}[theorem]{Corollary}
\theoremstyle{remark}
\newtheorem{remark}[theorem]{Remark}
\newcommand{\R}{\mathbb R}
\newcommand{\HH}{\mathbb R^N_+}
\newcommand{\dd}{\,\mathrm d}
\newcommand{\Lap}{\mathcal L}
\newcommand{\supp}{\operatorname{supp}}
\newcommand{\dist}{\operatorname{dist}}
\newcommand{\norm}[1]{\left\lVert #1\right\rVert}

\title[Absence of type I boundary blow-up]{Absence of type~I boundary blow-up for semilinear heat equations in general domains}
\author{Berikbol T. Torebek}
\address{Institute of Mathematics and Mathematical Modeling, Almaty, Kazakhstan \and SDU University, Kaskelen, Kazakhstan}
\email{torebek@math.kz}
\date{}
\subjclass[2020]{35K58, 35B44, 35B53, 35B65}
\keywords{Semilinear heat equation, boundary blow-up, type I blow-up, Liouville theorem}

\begin{document}
\begin{abstract}
In this paper, we study the classical question of whether solutions of the semilinear heat equation $u_t=\Delta u+|u|^{p-1}u$, $p>1$, with the zero Dirichlet condition can blow up on the boundary $\partial\Omega$ of a bounded non-convex domain $\Omega$. By the main result, a type~I estimate near a point $a\in\partial\Omega$ excludes blow-up at $a$, even for sign-changing solutions. Moreover, type~II blow-up may occur away from $a$. In particular, type~I solutions have no blow-up points on $\partial\Omega$, every singularity located there is locally of type~II, and such singularities do not exist in the Sobolev-subcritical case. For nonnegative solutions which satisfy a type~I bound in the whole domain, the absence of boundary blow-up was proved very recently by Fujishima and Ishige. In contrast, we assume the type I bound only near one boundary point, we allow sign-changing solutions, and our proof is different. Our technique of proof is based on a Liouville-type theorem in a half-space for bounded backward self-similar profiles, which may change sign. This theorem is proved for all $p>1$ by using a Pohozaev-type identity in the normal direction.
\end{abstract}
\maketitle

\section{Introduction}\label{sec:intro}

\subsection{Statement of the problem}
In this paper, we study the Cauchy--Dirichlet problem
\begin{equation}\label{eq:problem}
\begin{cases}
 u_t=\Delta u+|u|^{p-1}u,& (x,t)\in\Omega\times(0,T),\\
 u=0,& (x,t)\in\partial\Omega\times(0,T),\\
 u(\cdot,0)=u_0,& x\in\Omega,
\end{cases}
\end{equation}
where $N\geq1$, $p>1$, $\Omega\subset\R^N$ is a bounded domain with $C^{2+\alpha}$ boundary for some $\alpha\in(0,1)$, and $u_0\in L^\infty(\Omega)$ is a real-valued function. Throughout the paper, $0<T<\infty$ and $u$ is a real-valued solution of \eqref{eq:problem}, which is classical up to the lateral boundary for $t>0$ and bounded on $\Omega\times(0,t_1)$ for every $t_1<T$. Here $T$ is the maximal existence time or any finite time; in the second case the set $B(u)$ below describes the possible singularities at $t=T$. We use the notation
\[
 \beta=\frac{1}{p-1},\qquad f(\xi)=|\xi|^{p-1}\xi,\qquad
 p_S=\begin{cases}\dfrac{N+2}{N-2},&N\geq3,\\[3pt]+\infty,&N\leq2.\end{cases}
\]
The blow-up set of $u$ is defined by
\begin{equation}\label{eq:blowupset}
 B(u)=\bigl\{a\in\overline\Omega:\ \exists\,x_j\in\Omega,\ t_j\uparrow T\ \text{with}\ x_j\to a,\ |u(x_j,t_j)|\to\infty\bigr\}.
\end{equation}
If $T$ is a blow-up time, then the blow-up is said to be of \emph{type~I} if
\begin{equation}\label{eq:typeI}
 \limsup_{t\uparrow T}(T-t)^\beta\norm{u(t)}_{L^\infty(\Omega)}<\infty,
\end{equation}
and of \emph{type~II} otherwise. Note that $\beta$ is the blow-up rate of the ODE $v'=|v|^{p-1}v$. We also need a local version of \eqref{eq:typeI}. We say that $u$ satisfies a \emph{local type~I bound} at $a\in\overline\Omega$ if
\begin{equation}\label{eq:localI}
 \limsup_{t\uparrow T}(T-t)^\beta
 \norm{u(t)}_{L^\infty(\Omega\cap B_r(a))}<\infty\quad\text{for some }r>0.
\end{equation}
This condition gives no information on $u$ away from the point $a$.

\subsection{Historical background}
The location of blow-up points is one of the classical questions for \eqref{eq:problem}; we refer to the monograph \cite{QS} for more details. Friedman and McLeod \cite{FM} proved that positive solutions in convex domains do not blow up on the boundary. Later, Giga and Kohn \cite{GK1,GK2,GK3} introduced the similarity variables and gave a detailed description of type~I blow-up. In particular, they proved in \cite{GK2} that, for $p<p_S$, a point $a\in\partial\Omega$ is not a blow-up point if $\Omega$ is strictly star-shaped with respect to $a$. Without geometric assumptions, Ishige and Mizoguchi \cite{IM} proved that type~I solutions do not blow up on the boundary of a bounded smooth domain if $(N-2)p\leq N+2$. For the other values of $p$, the question of boundary blow-up in non-convex domains was stated as open by Fujishima and Ishige \cite[Section~1]{FI}. As a model case, they posed problem~(P) on radially symmetric solutions in an annulus.

For arbitrary $p>1$, Fujishima and Ishige \cite[Theorem~1.2]{FI} proved that nonnegative type~I solutions do not blow up on the boundary under the additional condition
\begin{equation}\label{eq:FI}
 \lim_{t\uparrow T}(T-t)^{\beta+1/2}
 \norm{\nabla u(t)}_{L^\infty(\Omega)}=0.
\end{equation}
Their theorem also gives ODE-type blow-up and information on the high level sets. In \cite[Corollary~1.1]{FI} they solved problem~(P): radially symmetric solutions in an annulus do not blow up on the boundary for every $p>1$. In the proof they obtained a type~I bound for such solutions and verified \eqref{eq:FI} by a blow-up argument. Similar results for systems were obtained in \cite{FIM}.

Very recently, Fujishima and Ishige \cite{FI2} removed the condition \eqref{eq:FI}. They proved that, for every $p>1$, nonnegative type~I solutions in a possibly unbounded uniformly $C^2$ domain do not blow up on the boundary \cite[Theorem~1.2]{FI2}. Moreover, if $u_0\in L^q(\Omega)$ for some $1\leq q<\infty$, then the blow-up set is a compact subset of $\Omega$ \cite[Corollary~1.3]{FI2}. Their proof consists of three steps. The first step is a Liouville-type theorem for nonnegative type~I ancient solutions in a half-space, which is based on the monotonicity in the normal direction \cite{PQS}. The second step is a decay estimate of the gradient in a boundary layer of width of order $\sqrt{T-t}$. The third step is the comparison argument of \cite{FI}. The nonnegativity of the solution is used in the first and in the third steps, and the type~I bound \eqref{eq:typeI} is assumed in the whole domain.

Let us also recall what is known about the type~I bound \eqref{eq:typeI}. For $p<p_S$, this bound holds in convex domains \cite{GMS1,GMS2} and, by the recent result of Miura, Takahashi and Zhanpeisov \cite{MTZ}, in non-convex domains for possibly sign-changing solutions. In a forthcoming note, Hisa, Takahashi and Zhanpeisov \cite{HTZ} exclude boundary blow-up for $p<p_S$ for possibly sign-changing solutions in uniformly $C^{2+\alpha}$ domains, without convexity or boundedness of the domain. Their proof is based on the type I estimate and the quasi-monotonicity formula of \cite{MTZ}, together with the classical arguments of Giga and Kohn.
Mizoguchi and Souplet \cite{MS} obtained a Gaussian nondegeneracy criterion which is valid up to the boundary. For $p>p_S$, Blatt and Struwe \cite{BS} proved a monotonicity formula of Pacard type and Morrey bounds up to the boundary in general smooth bounded domains, and they obtained partially regular self-similar tangent profiles at first blow-up points. Moreover, for $p>p_S$ type~II blow-up does occur, and the oscillatory examples in \cite{QSosc} show that a bound along a sequence of times is different from a uniform type~I bound.

Thus, for all $p>1$ the known results on boundary blow-up in non-convex domains concern nonnegative solutions which satisfy the type~I bound in the whole domain. Motivated by the above results, the following natural question arises.

\begin{quote}
\emph{Question.} Let $a\in\partial\Omega$ and assume that $u$ satisfies a type~I bound in a neighborhood of $a$. Can $a$ be a blow-up point, if there are no assumptions on the sign of $u$, on the shape of $\Omega$ and on the exponent $p$?
\end{quote}

The main purpose of this paper is to show that the answer is negative.

\subsection{Main results}
Now, we formulate the main result.

\begin{theorem}\label{thm:main}
Let $p>1$, let $u$ be as above, and let $a\in\partial\Omega$. If \eqref{eq:localI} holds, then there exist $\delta>0$, $t_0\in(0,T)$ and $C<\infty$ such that
\begin{equation}\label{eq:localbounded}
 \sup_{t_0<t<T}\norm{u(t)}_{L^\infty(\Omega\cap B_\delta(a))}\leq C.
\end{equation}
In particular, $a\notin B(u)$.
\end{theorem}

Note that Theorem~\ref{thm:main} is local: the solution may have type~II blow-up in other parts of the domain. Theorem~\ref{thm:main} has the following consequences.

\begin{corollary}\label{cor:main}
Let $p>1$ and let $u$ be as above. Then the following statements hold.
\begin{enumerate}
\item[\textup{(i)}] If the type~I bound \eqref{eq:typeI} holds, then there exist $d>0$ and $C<\infty$ such that
\begin{equation}\label{eq:strip}
 \sup_{0<t<T}\norm{u(t)}_{L^\infty(\{x\in\Omega:\,\dist(x,\partial\Omega)<d\})}\leq C.
\end{equation}
In particular, $B(u)\cap\partial\Omega=\varnothing$.
\item[\textup{(ii)}] If $a\in B(u)\cap\partial\Omega$, then for every $r>0$ we have
\begin{equation}\label{eq:localII}
 \limsup_{t\uparrow T}(T-t)^\beta
 \norm{u(t)}_{L^\infty(\Omega\cap B_r(a))}=+\infty .
\end{equation}
Thus, the solution has type~II blow-up. Moreover, there exist $x_j\in\Omega$ and $t_j\uparrow T$ such that $x_j\to a$ and $(T-t_j)^\beta|u(x_j,t_j)|\to\infty$.
\item[\textup{(iii)}] Let $1<p<p_S$ and let $T<\infty$ be the maximal existence time of $u$. Then we have the estimate \eqref{eq:strip} with some constants $d>0$ and $C<\infty$. In particular, $u$ does not blow up on $\partial\Omega$, without any sign condition.
\end{enumerate}
\end{corollary}

In other words, type~I solutions stay bounded in a neighborhood of $\partial\Omega$, every singularity on $\partial\Omega$ is locally of type~II, and such singularities do not exist for $1<p<p_S$.

\begin{figure}[ht]
\centering
\begin{tikzpicture}[scale=0.85]
 \draw[dashed,gray] (0,0) rectangle (4,3.2);
 \filldraw[fill=teal!15,draw=teal!70!black] (2,1.75) ellipse (1.6 and 1.15);
 \draw[red!70!black,dashed] (2,0.6) circle (0.3);
 \fill[red!70!black] (2,0.6) circle (1.6pt);
 \node[right] at (2.3,0.35) {$a$};
 \draw[->] (4.2,1.6) -- (4.8,1.6);
 \draw[dashed,red!70!black] (5,0) rectangle (9,3.2);
 \fill[teal!15] (5,1.1) .. controls (7,0.5) .. (9,1.1) -- (9,3.2) -- (5,3.2) -- cycle;
 \draw[teal!70!black] (5,1.1) .. controls (7,0.5) .. (9,1.1);
 \fill[red!70!black] (7,0.8) circle (1.6pt);
 \node[below] at (7,0.75) {$0$};
 \draw[->] (9.2,1.6) -- (9.8,1.6);
 \draw[dashed,gray] (10,0) rectangle (14,3.2);
 \fill[teal!15] (10,1.1) rectangle (14,3.2);
 \draw[teal!70!black] (10,1.1) -- (14,1.1);
 \fill[red!70!black] (12,1.1) circle (1.6pt);
 \node[below] at (12,1.05) {$0$};
 \node at (2,-0.45) {$\Omega$};
 \node at (7,-0.45) {$\Omega_s=e^{s/2}(\Omega-a)$};
 \node at (12,-0.45) {$\HH$};
\end{tikzpicture}
\caption{Dilation of $\Omega$ at a point $a\in\partial\Omega$. Left: the ball of radius $R\sqrt{T-t}$ centered at $a$. Middle: in the similarity variables this ball becomes $B_R$, and $\Omega$ becomes $\Omega_s$. Right: the half-space $\HH$, which is the limit of $\Omega_s$ as $s\to\infty$.}
\label{fig:zoom}
\end{figure}
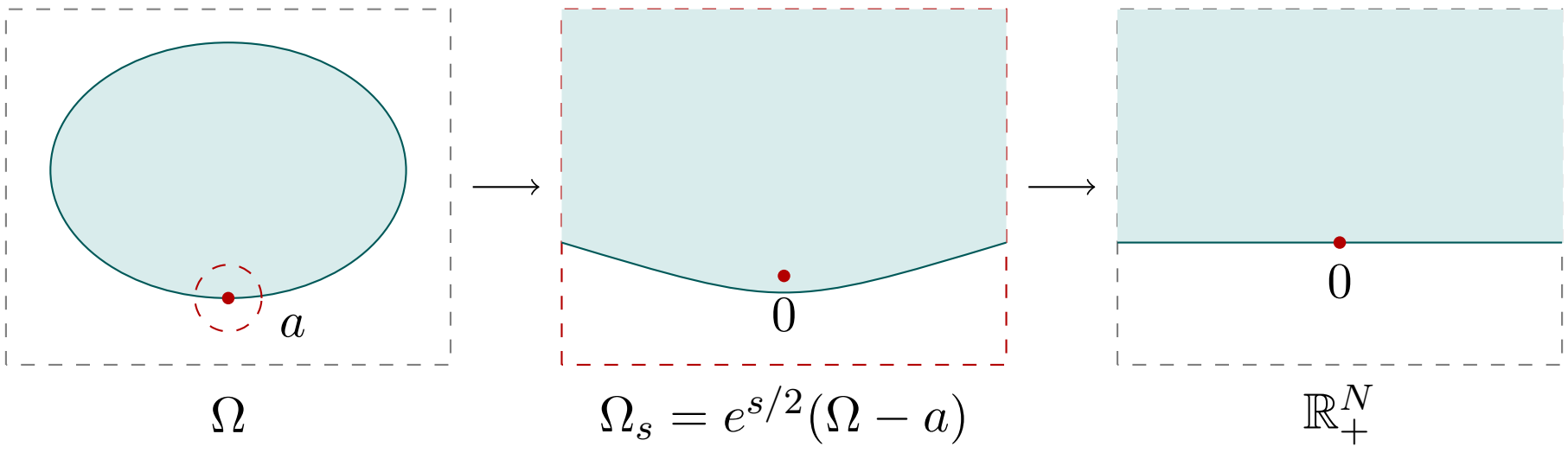

The key ingredient in the proof of Theorem~\ref{thm:main} is a Liouville-type theorem in a half-space. Let us explain how the half-space appears. In the similarity variables
\[
 y=\frac{x-a}{\sqrt{T-t}},\qquad s=-\log(T-t),
\]
the domain $\Omega$ becomes $\Omega_s=e^{s/2}(\Omega-a)$. In other words, we dilate $\Omega$ around the point $a$ with the factor $(T-t)^{-1/2}$. Since $\partial\Omega$ is of class $C^2$, in every fixed ball $B_R$ the sets $\Omega_s$ converge as $s\to\infty$ to the tangent half-space at $a$. The other parts of $\Omega$, together with possible singularities away from $a$, move to infinity (see Figure~\ref{fig:zoom}). By the local type~I bound \eqref{eq:localI}, the rescaled solution $(T-t)^\beta u$ is bounded by the same constant in every such ball. Hence, its limits along suitable sequences of times are stationary solutions in this half-space with the same estimate. We show that such limits are identically zero.

After a rotation, the half-space is $\HH=\{y=(y',z)\in\R^{N-1}\times\R:\ z>0\}$, and the limit profiles satisfy the problem in the following theorem.

\begin{theorem}[Liouville theorem in a half-space]\label{thm:liouville}
Let $W\in C^2(\HH)\cap C(\overline\HH)\cap L^\infty(\HH)$ is a real-valued solution of
\begin{equation}\label{eq:elliptic}
 \begin{cases}
 \Delta W-\tfrac12y\cdot\nabla W-\beta W+|W|^{p-1}W=0,&y\in\HH,\\
 W=0,&y\in\partial\HH,
 \end{cases}
\end{equation} for any $p>1,$
then $W\equiv0$. Here $\partial\HH=\{y=(y',z)\in\R^{N-1}\times\R:\ z=0\}.$
\end{theorem}

Theorem~\ref{thm:liouville} explains the difference between boundary points and interior points. At an interior point the dilated domains fill $\R^N$, where the constants $\pm\beta^\beta$ are nonzero bounded profiles for every $p>1$, and type~I blow-up does occur. For $p\leq p_S$ these are the only nonzero bounded profiles \cite{GK1}, and this is the origin of the classical restriction on $p$. In the half-space, the Dirichlet condition excludes the constants, and Theorem~\ref{thm:liouville} shows that there are no other bounded profiles, for every $p>1$ and without sign conditions. This scheme (a blow-up argument together with Liouville theorems in $\R^N$ and in a half-space) goes back to Gidas and Spruck \cite{GS}. Half-space Liouville theorems for positive entire or ancient solutions are classical tools in blow-up analysis \cite{PQS}, but, as noted in \cite{MTZ}, such results are in general not available for sign-changing solutions. For nonnegative $W$, the statement of Theorem~\ref{thm:liouville} was proved very recently in \cite[Proposition~2.2]{FI2} by using the monotonicity of $W$ in the normal direction, which is known for nonnegative solutions \cite{PQS}. Our proof does not use the sign of $W$.

\begin{remark}\label{rem:discussion}
Let us compare our results with the known ones.

(a) \emph{Comparison with \cite{FI2}.} For nonnegative solutions in bounded domains, Corollary~\ref{cor:main}\,(i) and \cite[Theorem~1.2]{FI2} give the same result: a type~I solution does not blow up on the boundary. The second statement of \cite[Theorem~1.2]{FI2}, that is, the decay of $(T-t)^{\beta+1/2}|\nabla u|$ in the boundary layer $\{\dist(x,\partial\Omega)\leq R\sqrt{T-t}\}$, also follows from Corollary~\ref{cor:main}\,(i). Indeed, by \eqref{eq:strip} and the boundary gradient estimates, we have boundedness of $\nabla u$ in $\{x\in\Omega:\,\dist(x,\partial\Omega)<d/2\}\times(T/2,T)$. The differences between the two papers are the following.

First, the solutions in \cite{FI2} are nonnegative, while our results hold for sign-changing solutions. The nonnegativity is used in \cite{FI2} in the Liouville theorem (through the monotonicity in the normal direction \cite{PQS}) and in the final comparison argument. Our proof does not use the sign of the solution: Theorem~\ref{thm:liouville} is proved by integral identities, and in the final step we apply Lemma~\ref{lem:decay} to $|u|$ after localization.

Second, the type~I bound in \cite{FI2} is assumed in the whole domain. Theorem~\ref{thm:main} needs only the local bound \eqref{eq:localI} at one boundary point, and type~II blow-up is allowed in other parts of the domain. This gives the local statement of Corollary~\ref{cor:main}\,(ii).

On the other hand, the results of \cite{FI2} hold in possibly unbounded uniformly $C^2$ domains, the Liouville theorem of \cite{FI2} is proved for nonnegative type~I ancient solutions and not only for stationary profiles, and for $u_0\in L^q(\Omega)$ with $1\leq q<\infty$ the blow-up set is a compact subset of $\Omega$ \cite[Corollary~1.3]{FI2}. We do not study these questions here.

\emph{Comparison with \cite{HTZ}.} For $1<p<p_S$ and bounded domains, Corollary 1.2 (iii) gives the same result as \cite{HTZ}. The result of \cite{HTZ} also holds in unbounded domains. The proofs are different: in \cite{HTZ} the quasi-monotonicity formula of \cite{MTZ} is used, while we obtain (iii) from Theorem 1.1 and the type I estimate of \cite{MTZ}. For $p\geq p_S$ the results of \cite{HTZ} do not apply.

(b) \emph{Relation with \cite{FI}.} The question on boundary blow-up in non-convex domains was left open in \cite[Section~1]{FI} outside the range of \cite{IM}. For nonnegative type~I solutions, this question was answered in \cite{FI2}, where the gradient condition \eqref{eq:FI} was removed from the boundary part of \cite[Theorem~1.2]{FI}. Corollary~\ref{cor:main}\,(i) answers this question for sign-changing type~I solutions and all $p>1$. We do not study the ODE-type blow-up and the level sets considered in \cite{FI}.

(c) Problem~(P) of \cite{FI} was solved in \cite[Corollary~1.1]{FI}. Our results give another proof. Indeed, once the type~I bound for radial solutions is known (see \cite{FI}), Corollary~\ref{cor:main}\,(i) implies \cite[Corollary~1.1]{FI} without the blow-up analysis of the gradient. Moreover, for non-radial or sign-changing solutions in an annulus, Corollary~\ref{cor:main}\,(iii) excludes boundary blow-up for $1<p<p_S$.

(d) Theorem~\ref{thm:main} replaces the star-shapedness of $\Omega$ and the condition $p<p_S$ of \cite{GK2} by a local type~I bound, and extends the result of \cite{IM} to all $p>1$ (for nonnegative solutions, see also \cite{FI2}).

(e) The local type~I bound cannot be removed. Del Pino, Musso and Wei \cite{dPMW} constructed, for $N\geq7$ and the supercritical exponent $p=(N+1)/(N-3)$, positive solutions of \eqref{eq:problem} in suitable domains, which blow up on a circle contained in a negatively curved part of $\partial\Omega$. Their blow-up is of type~II, in accordance with Corollary~\ref{cor:main}\,(ii) (see also \cite[Remark~1.4]{FI2}).

(f) The structure of the equation is important. Fila and Winkler \cite{FW} considered a reaction-diffusion-convection equation on a half-line with the zero Dirichlet condition and found a positive self-similar solution which blows up only at the boundary point. This is a boundary blow-up of type~I. The convection term there has the same scaling as the diffusion and the reaction. Hence, this term remains in the similarity variables, and the identities used in the proof of Theorem~\ref{thm:liouville} are not true for such equations.
\end{remark}

\subsection{Strategy of the proof}\label{subsec:strategy}
The proof of Theorem~\ref{thm:main} consists of three steps.

\emph{Step 1. Liouville theorem.} We multiply the equation in \eqref{eq:elliptic} by $W_z$ and by $zW$ with the Gaussian weight and integrate over $\HH$. A combination of the two identities has only nonnegative terms for every $p>1$, which gives $W\equiv0$. The Dirichlet condition is essential here.

\emph{Step 2. Energy and compactness.} We localize $u$ near $a$ by a cut-off function and pass to the similarity variables. In the energy identity of Giga and Kohn, the curvature of $\partial\Omega$ gives a term of order $e^{-s/2}$ (in convex domains this term has a good sign), and the cut-off gives an exponentially small term. Both terms are integrable in $s$. Hence, along a sequence of times, the localized solution converges to a bounded profile in the half-space, which is zero by Theorem~\ref{thm:liouville}.

\emph{Step 3. From smallness to boundedness.} A version of the Gaussian nondegeneracy argument of \cite{MS} with a forcing term (Lemma~\ref{lem:decay}) shows that this smallness implies a uniform bound of $u$ in a neighborhood of $a$.

Note that we need only a sequence of times, so the uniqueness of blow-up limits is not used.

The paper is organized as follows. In Section~\ref{sec:prelim} we recall some known facts and prove Lemma~\ref{lem:decay}. Section~\ref{sec:liouville} is devoted to the proof of Theorem~\ref{thm:liouville}. In Section~\ref{sec:proofi} we prove Theorem~\ref{thm:main} and Corollary~\ref{cor:main}.

\section{Preliminaries}\label{sec:prelim}
In this section, we collect some known facts which will be used in the proofs of the main results.

\subsection{Similarity variables}\label{subsec:simvar}
Throughout the paper, we use the notation
\[
 \rho(y)=e^{-|y|^2/4},\qquad
 \dd\gamma(y)=(4\pi)^{-N/2}\rho(y)\dd y,\qquad
 \norm{g}_q=\norm{g}_{L^q(\R^N,\gamma)},\qquad
 \Lap=\Delta-\tfrac12y\cdot\nabla .
\]
Note that $\gamma$ is a probability measure and
\begin{equation}\label{eq:Ldiv}
 \rho\,\Lap g=\operatorname{div}(\rho\nabla g).
\end{equation}
For $b\in\R^N$ we set
\begin{equation}\label{eq:simvar}
 s=-\log(T-t),\qquad y=e^{s/2}(x-b),\qquad w_b(y,s)=e^{-\beta s}u\bigl(b+e^{-s/2}y,\,T-e^{-s}\bigr).
\end{equation}
The function $w_b$ is defined for $y\in\Omega_{b,s}:=e^{s/2}(\Omega-b)$ and satisfies (see \cite{GK1})
\begin{equation}\label{eq:simeq}
 \partial_sw_b=\Lap w_b-\beta w_b+f(w_b)\quad\text{in }\Omega_{b,s},\qquad w_b=0\ \text{on }\partial\Omega_{b,s}.
\end{equation}
Since $|w_b(y,s)|=(T-t)^\beta|u(x,t)|$, a local type~I bound near $b$ means that $w_b$ is bounded near $y=0$ uniformly in $s$. Bounded stationary solutions of \eqref{eq:simeq} in $\R^N$ or in a half-space are called \emph{backward self-similar profiles}.

\subsection{Energy identity}\label{subsec:identity}
Let $a\in\partial\Omega$ and $\Omega_s=\Omega_{a,s}=e^{s/2}(\Omega-a)$. We denote by $\nu_s$ the outward unit normal to $\partial\Omega_s$. For a function $v(y,s)$, $y\in\Omega_s$, we consider the energy of Giga and Kohn
\begin{equation}\label{eq:energy}
 E(s)=\int_{\Omega_s}\left(\frac12|\nabla v|^2+\frac\beta2v^2-\frac{|v|^{p+1}}{p+1}\right)\rho\dd y.
\end{equation}
For $G=0$ the following identity is well known; see \cite{GK1,GK2,GK3,MTZ}. Below we use this identity for the equation with a forcing term.

\begin{lemma}\label{lem:identity}
Let $s_1<s_2$ and let $v$ be a function such that $(x,s)\mapsto v(e^{s/2}(x-a),s)$ is classical up to the lateral boundary on $\overline\Omega\times[s_1,s_2]$. Assume that
\begin{equation}\label{eq:veqgeneral}
 v_s=\Lap v-\beta v+f(v)+G\quad\text{in }\Omega_s,\qquad v=0\quad\text{on }\partial\Omega_s,
\end{equation}
where $G$ is a bounded measurable function. Then $E$ is absolutely continuous on $[s_1,s_2]$ and, for almost every $s$,
\begin{equation}\label{eq:Eidentity}
 E'(s)=-\int_{\Omega_s}v_s^2\rho\dd y+\int_{\Omega_s}Gv_s\rho\dd y
 -\frac14\int_{\partial\Omega_s}(y\cdot\nu_s)|\partial_{\nu_s}v|^2\rho\dd S_y.
\end{equation}
\end{lemma}

\begin{proof}
The points of $\partial\Omega_s$ move with the velocity $y/2$. Hence, for a smooth function $F(y,s)$ we have
\[
 \frac{\dd}{\dd s}\int_{\Omega_s}F\dd y=\int_{\Omega_s}F_s\dd y+\frac12\int_{\partial\Omega_s}F\,(y\cdot\nu_s)\dd S_y .
\]
We apply this formula to the function under the integral in \eqref{eq:energy}. Integrating by parts and using \eqref{eq:Ldiv} and $v=0$ on $\partial\Omega_s$, we obtain
\begin{equation}\label{eq:Eprime1}
 E'(s)=\int_{\Omega_s}\bigl(-\Lap v+\beta v-f(v)\bigr)v_s\rho\dd y
 +\int_{\partial\Omega_s}\Bigl(v_s\,\partial_{\nu_s}v+\frac14(y\cdot\nu_s)|\nabla v|^2\Bigr)\rho\dd S_y .
\end{equation}
By \eqref{eq:veqgeneral}, we have $-\Lap v+\beta v-f(v)=G-v_s$ in $\Omega_s$. Next, since $v=0$ on $\partial\Omega_s$, we have $\nabla v=(\partial_{\nu_s}v)\nu_s$ on $\partial\Omega_s$. Differentiating the equality $v(e^{s/2}(x-a),s)=0$, $x\in\partial\Omega$, with respect to $s$, we get
\[
 v_s=-\frac12y\cdot\nabla v=-\frac12(y\cdot\nu_s)\,\partial_{\nu_s}v\quad\text{on }\partial\Omega_s .
\]
Inserting these relations into \eqref{eq:Eprime1}, we arrive at \eqref{eq:Eidentity}. As usual, the calculation is justified by a regularization in time.
\end{proof}

Without the boundary term and for $G=0$, the identity \eqref{eq:Eidentity} means that \eqref{eq:simeq} is the gradient flow of $E$. The boundary term appears because $\partial\Omega_s$ moves. For convex domains we have $y\cdot\nu_s\geq0$ and this term is nonpositive, but in general it has no sign.

\subsection{The Ornstein--Uhlenbeck semigroup}\label{subsec:OU}
Let $S(h)=e^{h\Lap}$, $h\geq0$, be the semigroup generated by $\Lap$ in $L^2(\gamma)$. By the Mehler formula, we have
\begin{equation}\label{eq:Mehler}
 S(h)g(y)=\int_{\R^N}g\bigl(e^{-h/2}y+\sqrt{1-e^{-h}}\,z\bigr)\dd\gamma(z).
\end{equation}

\begin{lemma}\label{lem:OU}
Let $h>0$. Then the following properties hold.
\begin{enumerate}
\item[\textup{(i)}] $S(h)$ is positive and $\norm{S(h)g}_q\leq\norm{g}_q$ for all $1\leq q\leq\infty$.
\item[\textup{(ii)}] If $q\geq2$ and $q-1\leq e^{h}$, then $\norm{S(h)g}_q\leq\norm{g}_2$.
\item[\textup{(iii)}] $|S(h)g(0)|\leq(1-e^{-2h})^{-N/4}\norm{g}_2$.
\item[\textup{(iv)}] $\gamma(\{|z|\geq R\})\leq2^{N/2}e^{-R^2/8}$ for all $R\geq0$. In particular, if $0\leq g\leq G_0$ and $g=0$ in $B_R$, then $0\leq S(h)g(0)\leq2^{N/2}G_0e^{-R^2/8}$.
\end{enumerate}
\end{lemma}

\begin{proof}
Properties (i) and (ii) are well known; (ii) is the hypercontractivity estimate of Nelson \cite{Nelson}. Let us prove (iii). We put $\theta=e^{-h/2}$. By \eqref{eq:Mehler} with $y=0$ and the change of variables $\xi=\sqrt{1-\theta^2}\,z$, we have
\[
 S(h)g(0)=\int_{\R^N}g(\xi)K_h(\xi)\dd\gamma(\xi),\qquad K_h(\xi)=(1-\theta^2)^{-N/2}\exp\Bigl(-\frac{\theta^2|\xi|^2}{4(1-\theta^2)}\Bigr).
\]
A direct calculation gives $\norm{K_h}_2^2=(1-\theta^4)^{-N/2}$, and (iii) follows from the Cauchy--Schwarz inequality. Finally,
\[
 \gamma(\{|z|\geq R\})\leq e^{-R^2/8}\int_{\R^N}e^{|z|^2/8}\dd\gamma(z)=2^{N/2}e^{-R^2/8},
\]
and if $g=0$ in $B_R$, then $g(\sqrt{1-\theta^2}\,z)=0$ for $|z|<R$. Hence, (iv) follows from \eqref{eq:Mehler}.
\end{proof}

We also need the following comparison principle.

\begin{lemma}\label{lem:comparison}
Let $c\in\R$, $b<b'$, and let $Z$ be a bounded continuous function on $\R^N\times[b,b']$ such that
\[
 Z_s\leq\Lap Z+cZ+F\quad\text{in }\mathcal D'(\R^N\times(b,b')),
\]
where $F$ is a bounded measurable function. Then, for all $b\leq s\leq b'$,
\[
 Z(s)\leq e^{c(s-b)}S(s-b)Z(b)+\int_b^se^{c(s-\tau)}S(s-\tau)F(\tau)\dd\tau .
\]
\end{lemma}

Lemma~\ref{lem:comparison} is the classical comparison principle for the heat equation, written in the variables $(y,s)$. Indeed, the function $\widetilde Z(x,r)=e^{-c(s-b)}Z(e^{(s-b)/2}x,s)$ with $r=1-e^{-(s-b)}$ satisfies $\widetilde Z_r-\Delta\widetilde Z\leq\widetilde F$ with a bounded function $\widetilde F$, and \eqref{eq:Mehler} is the heat semigroup in these variables.

\subsection{Decay of small solutions}\label{sec:decay}
The following lemma is a version of the Gaussian nondegeneracy argument of \cite{MS}, in which we allow a forcing term supported far from the origin.

\begin{lemma}\label{lem:decay}
Let $M,G_0,\kappa>0$ and $h=\log(2p-1)$. Then there exist constants $\eta>0$, $\sigma_*\in\R$ and $C>0$, which depend only on $N,p,M,G_0$ and $\kappa$, with the following property. Let $\sigma\geq\sigma_*$ and let $Z$ be a bounded continuous function on $\R^N\times[\sigma,\infty)$ such that $0\leq Z\leq M$ and
\begin{equation}\label{eq:subsol}
 Z_s\leq\Lap Z-\beta Z+Z^p+g\quad\text{in }\mathcal D'(\R^N\times(\sigma,\infty)),
\end{equation}
where $g$ is a measurable function such that
\begin{equation}\label{eq:gassump}
 0\leq g\leq G_0\qquad\text{and}\qquad g(y,s)=0\quad\text{for }|y|<\kappa e^{s/2}.
\end{equation}
If $\norm{Z(\sigma)}_2\leq\eta$, then
\begin{equation}\label{eq:point}
 Z(0,s)\leq Ce^{-\beta(s-\sigma)}\qquad\text{for all }s\geq\sigma+h.
\end{equation}
\end{lemma}

Let us explain the idea of the proof. The linear part $\Lap-\beta$ gives the decay $e^{-\beta s}$ in $L^2(\gamma)$, and we have to show that the term $Z^p$ does not change this decay if $Z$ is small. The difficulty is that $\norm{Z^p}_2=\norm{Z}_{2p}^p$ is not controlled by $\norm{Z}_2$. However, by Lemma~\ref{lem:OU}\,(ii), the semigroup $S(h)$ maps $L^2(\gamma)$ into $L^{2p}(\gamma)$. This gives a closed inequality for the function $X$ defined in \eqref{eq:X} below.

\begin{proof}
Let $\eta\in(0,1]$ be a constant which will be chosen later and which depends only on $p$ and $M$. We put
\[
 k=M^{p-1},\qquad F(s)=\norm{Z(s)}_2 .
\]

\emph{Estimate of $g$.} By \eqref{eq:gassump} and Lemma~\ref{lem:OU}\,(iv), for $q=2$ and $q=2p$ we have
\[
 \norm{g(s)}_q^q\leq G_0^q\,\gamma\bigl(\{|y|\geq\kappa e^{s/2}\}\bigr)\leq2^{N/2}G_0^q\exp\Bigl(-\frac{\kappa^2}{8}e^s\Bigr).
\]
Hence, $\norm{g(s)}_2+\norm{g(s)}_{2p}\leq2^{1+N/4}G_0\exp(-c_0e^s)$ with $c_0=\kappa^2/(16p)$. Since $e^s\geq e^\sigma(1+s-\sigma)$ for $s\geq\sigma$, we have
\[
 \exp(-c_0e^s)\leq\exp(-c_0e^\sigma)\,e^{-(\beta+1)(s-\sigma)}\qquad\text{if }c_0e^\sigma\geq\beta+1 .
\]
Therefore, we can choose $\sigma_*$ such that, for all $\sigma\geq\sigma_*$,
\begin{equation}\label{eq:small}
 \norm{g(s)}_2+\norm{g(s)}_{2p}\leq\eta e^{-(\beta+1)(s-\sigma)}\qquad\text{for all }s\geq\sigma.
\end{equation}

\emph{Two integral inequalities.} Since $0\leq Z\leq M$, we have $Z^p\leq kZ$, and \eqref{eq:subsol} gives $Z_s\leq\Lap Z+kZ+g$. Applying Lemma~\ref{lem:comparison} to this inequality and to \eqref{eq:subsol}, for $\sigma\leq b\leq s$ we obtain
\begin{align}
 Z(s)&\leq e^{k(s-b)}S(s-b)Z(b)+\int_b^se^{k(s-\tau)}S(s-\tau)g(\tau)\dd\tau,\label{eq:linearcomp}\\
 Z(s)&\leq e^{-\beta(s-b)}S(s-b)Z(b)+\int_b^se^{-\beta(s-\tau)}S(s-\tau)\bigl(Z(\tau)^p+g(\tau)\bigr)\dd\tau.\label{eq:duhamel}
\end{align}
All the terms here are nonnegative, so we can take the norms in $L^q(\gamma)$.

\emph{Estimate in $L^2(\gamma)$ for $\sigma\leq s\leq\sigma+h$.} We take the norm in $L^2(\gamma)$ in \eqref{eq:linearcomp} with $b=\sigma$. By Lemma~\ref{lem:OU}\,(i), \eqref{eq:small} and $\norm{Z(\sigma)}_2\leq\eta$, we get
\begin{equation}\label{eq:early}
 F(s)\leq e^{kh}\Bigl(\norm{Z(\sigma)}_2+\int_\sigma^s\norm{g(\tau)}_2\dd\tau\Bigr)\leq2e^{kh}\eta,\qquad\sigma\leq s\leq\sigma+h .
\end{equation}

\emph{Estimate in $L^{2p}(\gamma)$ for $s\geq\sigma+h$.} We take the norm in $L^{2p}(\gamma)$ in \eqref{eq:linearcomp} with $b=s-h$. Since $2p-1=e^h$, Lemma~\ref{lem:OU}\,(ii) gives $\norm{S(h)Z(s-h)}_{2p}\leq F(s-h)$. Using also Lemma~\ref{lem:OU}\,(i) and \eqref{eq:small}, we obtain
\begin{equation}\label{eq:delay}
 \norm{Z(s)}_{2p}\leq e^{kh}F(s-h)+e^{kh}\int_{s-h}^s\norm{g(\tau)}_{2p}\dd\tau
 \leq e^{kh}F(s-h)+C_1\eta e^{-(\beta+1)(s-\sigma)},
\end{equation}
where $C_1=e^{(k+\beta+1)h}$.

\emph{A closed inequality.} We define
\begin{equation}\label{eq:X}
 X(s)=\sup_{\sigma\leq\tau\leq s}e^{\beta(\tau-\sigma)}F(\tau),\qquad s\geq\sigma.
\end{equation}
The function $X$ is nondecreasing and continuous. Let $s\geq\sigma+h$ and $\sigma+h\leq\tau\leq s$. Then $F(\tau-h)\leq e^{\beta h}e^{-\beta(\tau-\sigma)}X(s)$, and from \eqref{eq:delay} we deduce that
\begin{equation}\label{eq:Lq}
 \norm{Z(\tau)}_{2p}\leq C_1\bigl(X(s)+\eta\bigr)e^{-\beta(\tau-\sigma)},\qquad\sigma+h\leq\tau\leq s.
\end{equation}
Now we take the norm in $L^2(\gamma)$ in \eqref{eq:duhamel} with $b=\sigma+h$. Since $\norm{Z^p}_2=\norm{Z}_{2p}^p$, Lemma~\ref{lem:OU}\,(i) gives
\[
 F(s)\leq e^{-\beta(s-\sigma-h)}F(\sigma+h)+\int_{\sigma+h}^se^{-\beta(s-\tau)}\Bigl(\norm{Z(\tau)}_{2p}^p+\norm{g(\tau)}_2\Bigr)\dd\tau .
\]
We multiply this inequality by $e^{\beta(s-\sigma)}$ and use \eqref{eq:early}, \eqref{eq:Lq} and \eqref{eq:small}. Taking into account that $p\beta=\beta+1$, we get
\[
 e^{\beta(s-\sigma)}F(s)\leq2e^{(k+\beta)h}\eta+\Bigl(C_1^p\bigl(X(s)+\eta\bigr)^p+\eta\Bigr)\int_{\sigma+h}^se^{-(\tau-\sigma)}\dd\tau
 \leq C_2\eta+C_1^p\bigl(X(s)+\eta\bigr)^p,
\]
where $C_2=2e^{(k+\beta)h}+1$. By \eqref{eq:early}, the same inequality holds for $\sigma\leq s\leq\sigma+h$. Since the right-hand side is nondecreasing in $s$, we arrive at
\begin{equation}\label{eq:bootstrap}
 X(s)\leq C_2\eta+C_1^p\bigl(X(s)+\eta\bigr)^p\qquad\text{for all }s\geq\sigma.
\end{equation}

\emph{Choice of $\eta$.} We choose $\eta\in(0,1]$ such that $C_1^p(2C_2+1)^p\eta^{p-1}<C_2$. We claim that $X(s)<2C_2\eta$ for all $s\geq\sigma$. Indeed, $X(\sigma)=F(\sigma)\leq\eta<2C_2\eta$. If the claim is not true, then by continuity there exists $s_1>\sigma$ such that $X(s_1)=2C_2\eta$, and \eqref{eq:bootstrap} gives
\[
 2C_2\eta\leq C_2\eta+C_1^p(2C_2+1)^p\eta^p<2C_2\eta,
\]
which is a contradiction. Therefore,
\begin{equation}\label{eq:decay}
 \norm{Z(s)}_2\leq2C_2\eta\,e^{-\beta(s-\sigma)}\qquad\text{for all }s\geq\sigma.
\end{equation}

\emph{Pointwise estimate.} Let $s\geq\sigma+h$. We take $y=0$ and $b=s-h$ in \eqref{eq:linearcomp}. By Lemma~\ref{lem:OU}\,(iii) and \eqref{eq:decay}, the first term is not greater than
\[
 e^{kh}(1-e^{-2h})^{-N/4}F(s-h)\leq Ce^{-\beta(s-\sigma)} .
\]
For $s-h\leq\tau\leq s$, the function $g(\tau)$ is zero in the ball of radius $\kappa e^{(s-h)/2}$. Hence, by Lemma~\ref{lem:OU}\,(iv), the second term is not greater than
\[
 he^{kh}\,2^{N/2}G_0\exp\Bigl(-\frac{\kappa^2}{8}e^{s-h}\Bigr)\leq C\exp(-c_1e^s),\qquad c_1=\frac{\kappa^2}{8}e^{-h}.
\]
As above, $\exp(-c_1e^s)\leq e^{-\beta(s-\sigma)}$ if $c_1e^\sigma\geq\beta$. Taking $\sigma_*$ larger if necessary, we obtain \eqref{eq:point}. The proof is complete.
\end{proof}

\section{Proof of Theorem \ref{thm:liouville}}\label{sec:liouville}
In this section, we prove Theorem~\ref{thm:liouville}. The idea is to multiply the equation by $W_z$ and by $zW$ with the weight $\rho$, where $z$ is the normal variable, and to integrate over $\HH$.

\begin{proof}[Proof of Theorem \ref{thm:liouville}]
We write $y=(y',z)$ and recall that $\rho(y)=e^{-|y|^2/4}$, so that $\partial_z\rho=-\frac z2\rho$. We also put
\[
 Q(\xi)=-\frac\beta2\xi^2+\frac{|\xi|^{p+1}}{p+1},\qquad Q'(\xi)=-\beta\xi+f(\xi).
\]
By \eqref{eq:Ldiv}, the equation in \eqref{eq:elliptic} can be written in the form
\begin{equation}\label{eq:normal}
 \operatorname{div}(\rho\nabla W)+\rho\,Q'(W)=0\quad\text{in }\HH.
\end{equation}

\emph{Regularity.} First we show that $W\in C^2(\overline\HH)$ and
\begin{equation}\label{eq:Wbounds}
 \norm{W}_{L^\infty(\HH)}+\norm{\nabla W}_{L^\infty(\HH)}
 +\norm{D^2W}_{L^\infty(\HH)}<\infty.
\end{equation}
Let $U(x,t)=(-t)^{-\beta}W\bigl(x/\sqrt{-t}\bigr)$ for $x\in\overline\HH$ and $t<0$. By \eqref{eq:elliptic}, a direct calculation shows that
\[
 U_t=\Delta U+f(U)\quad\text{in }\HH\times(-\infty,0),\qquad U=0\quad\text{on }\partial\HH\times(-\infty,0).
\]
Moreover, $|U|\leq2^\beta\norm{W}_{L^\infty(\HH)}$ for $-2\leq t\leq-1/2$. Hence, by the interior and boundary parabolic estimates (see \cite{Lieberman}), the functions $\nabla U$ and $D^2U$ are bounded and continuous in $\overline\HH\times\{-1\}$. Since $W=U(\cdot,-1)$, we obtain \eqref{eq:Wbounds}. In particular, $\nabla_{y'}W=0$ on $\partial\HH$, that is,
\begin{equation}\label{eq:bdrygrad}
 |\nabla W|^2=W_z^2\quad\text{on }\partial\HH.
\end{equation}
In view of \eqref{eq:Wbounds} and the decay of $\rho$, all the integrals below are finite and the integrations by parts over $\HH$ are justified. For $N=1$ the integral over $\partial\HH$ means the value at $z=0$.

\emph{The first identity.} We multiply \eqref{eq:normal} by $W_z$. Using $\partial_z\rho=-\frac z2\rho$, we have
\begin{align*}
 \operatorname{div}(\rho\nabla W)\,W_z&=\operatorname{div}(\rho W_z\nabla W)-\frac12\partial_z\bigl(\rho|\nabla W|^2\bigr)-\frac z4\rho|\nabla W|^2,\\
 \rho\,Q'(W)\,W_z&=\partial_z\bigl(\rho\,Q(W)\bigr)+\frac z2\rho\,Q(W).
\end{align*}
We integrate these equalities over $\HH$. The outward normal to $\partial\HH$ is $-e_z$. Hence, by \eqref{eq:bdrygrad} and $Q(W)=0$ on $\partial\HH$, we get
\[
 \int_{\HH}\operatorname{div}(\rho W_z\nabla W)\dd y=\int_{\HH}\partial_z\bigl(\rho|\nabla W|^2\bigr)\dd y=-\int_{\partial\HH}W_z^2\rho\dd y',\quad
 \int_{\HH}\partial_z\bigl(\rho\,Q(W)\bigr)\dd y=0.
\]
Therefore,
\begin{equation}\label{eq:id1}
 \frac12\int_{\partial\HH}W_z^2\rho\dd y'+\frac14\int_{\HH}z|\nabla W|^2\rho\dd y+\frac\beta4\int_{\HH}zW^2\rho\dd y
 =\frac1{2(p+1)}\int_{\HH}z|W|^{p+1}\rho\dd y.
\end{equation}

\emph{The second identity.} Next, we multiply \eqref{eq:normal} by $zW$. We have
\[
 \operatorname{div}(\rho\nabla W)\,zW=\operatorname{div}(\rho zW\nabla W)-z\rho|\nabla W|^2-\rho WW_z,\qquad
 \rho WW_z=\frac12\partial_z\bigl(\rho W^2\bigr)+\frac z4\rho W^2.
\]
Since $W=0$ on $\partial\HH$, the integrals of $\operatorname{div}(\rho zW\nabla W)$ and of $\partial_z(\rho W^2)$ over $\HH$ are zero. Moreover, $Q'(W)W=-\beta W^2+|W|^{p+1}$. Hence, integrating over $\HH$, we obtain
\begin{equation}\label{eq:id2}
 \int_{\HH}z|W|^{p+1}\rho\dd y=\int_{\HH}z|\nabla W|^2\rho\dd y+\Bigl(\beta+\frac14\Bigr)\int_{\HH}zW^2\rho\dd y.
\end{equation}

\emph{Conclusion.} Inserting \eqref{eq:id2} into \eqref{eq:id1}, we get
\[
 \frac12\int_{\partial\HH}W_z^2\rho\dd y'+\Bigl(\frac14-\frac1{2(p+1)}\Bigr)\int_{\HH}z|\nabla W|^2\rho\dd y
 +\Bigl(\frac\beta4-\frac{4\beta+1}{8(p+1)}\Bigr)\int_{\HH}zW^2\rho\dd y=0.
\]
Since $\beta(p-1)=1$, we have
\[
 \frac14-\frac1{2(p+1)}=\frac{p-1}{4(p+1)},\qquad
 \frac\beta4-\frac{4\beta+1}{8(p+1)}=\frac{2\beta(p-1)-1}{8(p+1)}=\frac1{8(p+1)} .
\]
Consequently,
\begin{equation}\label{eq:id3}
 \frac12\int_{\partial\HH}W_z^2\rho\dd y'+\frac{p-1}{4(p+1)}\int_{\HH}z|\nabla W|^2\rho\dd y
 +\frac1{8(p+1)}\int_{\HH}zW^2\rho\dd y=0.
\end{equation}
For every $p>1$ all the terms in \eqref{eq:id3} are nonnegative. Therefore, $\int_{\HH}zW^2\rho\dd y=0$, which gives $W\equiv0$ in $\HH$. The proof is complete.
\end{proof}

\begin{remark}\label{rem:liouville}
(a) The sign of $W$ is not used in the proof. In particular, a bounded backward self-similar profile in $\R^N$ which is odd with respect to a hyperplane through the origin is identically zero. For nonnegative profiles, another proof was given in \cite[Proposition~2.2]{FI2}. In that proof $W_z$ is a positive solution of the linearized equation, which gives a stability inequality. In our proof $W_z$ is used only as a multiplier, and its sign is not needed.

(b) The Pohozaev identity of \cite{GK1} in $\R^N$ gives the result only for $p\leq p_S$. In \eqref{eq:id3} all the coefficients are positive for every $p>1$. Here the Dirichlet condition is essential, because this condition gives the sign of the boundary term in \eqref{eq:id1}.

(c) The proof uses the variational structure of the equation. A convection term with the same scaling, as in \cite{FW}, adds to \eqref{eq:id1} a term without sign. For such equations boundary blow-up of type~I does occur; see Remark~\ref{rem:discussion}\,(f).
\end{remark}

\section{Proof of Theorem \ref{thm:main} and Corollary \ref{cor:main}}\label{sec:proofi}

\subsection{Localization}\label{subsec:loc}
Assume that \eqref{eq:localI} holds at $a\in\partial\Omega$. Then there exist $r>0$, $M_0<\infty$ and $t_1<T$ such that
\begin{equation}\label{eq:localbound}
 |u(x,t)|\leq M_0(T-t)^{-\beta}\qquad\text{for }x\in\Omega\cap B_{4r}(a),\ t_1<t<T.
\end{equation}
After a translation and a rotation, we may assume that $a=0$ and that the interior tangent half-space at $a$ is $\HH$.

Let $\chi\in C_c^\infty(B_{2r}(a))$ be such that $0\leq\chi\leq1$ and $\chi=1$ in $B_r(a)$. For $b\in B_{r/2}(a)$ we use the variables \eqref{eq:simvar} and set
\[
 \chi_b(y,s)=\chi(b+e^{-s/2}y),\qquad v_b=\chi_bw_b .
\]
Note that the cut-off function is centered at $a$ for every $b$. We extend $v_b$ by zero outside $\Omega_{b,s}$.

\emph{The equation for $v_b$.} By \eqref{eq:simeq} and $(\chi_b)_s=-\frac12y\cdot\nabla\chi_b$, a direct calculation gives
\begin{align}
 &(v_b)_s=\Lap v_b-\beta v_b+f(v_b)+G_b\quad\text{in }\Omega_{b,s},\qquad v_b=0\quad\text{on }\partial\Omega_{b,s},\label{eq:veq}\\
 &G_b=(\chi_b-\chi_b^p)f(w_b)-2\nabla\chi_b\cdot\nabla w_b-w_b\Delta\chi_b.\label{eq:source}
\end{align}
We extend $G_b$ by zero outside $\Omega_{b,s}$. If $G_b(y,s)\neq0$, then the point $x=b+e^{-s/2}y$ satisfies $r\leq|x-a|\leq2r$. Since $|b-a|<r/2$, this gives $|x-b|\geq r/2$. Hence,
\begin{equation}\label{eq:support}
 G_b(y,s)=0\qquad\text{for }|y|<\tfrac r2e^{s/2}.
\end{equation}

\emph{Bounds for $v_b$ and $G_b$.} Let $t_2\in(t_1,T)$ be such that $T-t_2\leq r^2$ and $2t_2-T\geq t_1$. First we show that
\begin{equation}\label{eq:grad}
 (T-t)^{\beta+1/2}|\nabla u(x,t)|\leq C\qquad\text{for }x\in\overline\Omega\cap B_{2r}(a),\ t_2<t<T.
\end{equation}
Let $t_2<t<T$, $\ell=\sqrt{T-t}$ and $x\in\overline\Omega\cap B_{2r}(a)$. Then $\ell\leq r$, and the function
\[
 U(\xi,\tau)=\ell^{2\beta}u(x+\ell\xi,t+\ell^2\tau),\qquad|\xi|<2,\ -1<\tau\leq0,
\]
is a solution of the same equation in the domain $\ell^{-1}(\Omega-x)$ with the zero Dirichlet condition. Since $x+\ell\xi\in B_{4r}(a)$ and $t_1<t+\ell^2\tau\leq t$, we have $|U|\leq M_0$ by \eqref{eq:localbound}. Since $\ell\leq r$, the boundaries of these domains are uniformly of class $C^{2+\alpha}$. Hence, the interior and boundary gradient estimates (see \cite{Lieberman}) give $|\nabla_\xi U(0,0)|\leq C$, which is \eqref{eq:grad}.

Now let $s_0=-\log(T-t_2)$ and $s\geq s_0$. On the support of $\chi_b$ we have $x\in B_{2r}(a)$. Hence, by \eqref{eq:localbound} and \eqref{eq:grad}, we have $|w_b|\leq M_0$ and $|\nabla w_b|\leq C$ there. Moreover, $|\nabla\chi_b|\leq Ce^{-s/2}$ and $|\Delta\chi_b|\leq Ce^{-s}$. Therefore, there exist constants $M$ and $M_1$ such that
\begin{equation}\label{eq:vbound}
 |v_b|+|\nabla v_b|\leq M,\qquad|G_b|\leq M_1\qquad\text{for all }b\in B_{r/2}(a),\ s\geq s_0.
\end{equation}
Since $v_b=0$ on $\partial\Omega_{b,s}$, the zero extension of $v_b(\cdot,s)$ is Lipschitz continuous in $\R^N$ with the constant $M$.

\subsection{Energy estimate}\label{subsec:energy}
In this subsection and in the next one we take $b=a$ and write $v=v_a$, $G=G_a$, $\Omega_s=\Omega_{a,s}$. Let $E$ be the energy \eqref{eq:energy} of $v$. We need the following simple property of $\partial\Omega$.

\begin{lemma}\label{lem:geometry}
There exists a constant $C=C(\Omega)$ such that, for all $a\in\partial\Omega$ and $s\in\R$,
\begin{equation}\label{eq:geometry}
 |y\cdot\nu_s(y)|\leq Ce^{-s/2}|y|^2\quad\text{for }y\in\partial\Omega_s,\qquad
 \int_{\partial\Omega_s}|y|^2\rho\dd S_y\leq C .
\end{equation}
\end{lemma}
\begin{proof}
Since $\partial\Omega$ is compact and of class $C^2$, the domain $\Omega$ satisfies the uniform interior and exterior ball conditions. As is well known, this gives $|(x-a)\cdot\nu(x)|\leq C|x-a|^2$ for all $a,x\in\partial\Omega$. For $y=e^{s/2}(x-a)$ we have $\nu_s(y)=\nu(x)$, and the first inequality in \eqref{eq:geometry} follows. Next, we have $\mathcal H^{N-1}(\partial\Omega\cap B_R(x))\leq CR^{N-1}$ for all $x\in\R^N$ and $R>0$. By scaling, the same inequality holds for $\partial\Omega_s$ with the same constant. Hence,
\[
 \int_{\partial\Omega_s}|y|^2\rho\dd S_y\leq\sum_{j=0}^\infty(j+1)^2e^{-j^2/4}\,\mathcal H^{N-1}(\partial\Omega_s\cap B_{j+1}(0))
 \leq C\sum_{j=0}^\infty(j+1)^{N+1}e^{-j^2/4}<\infty,
\]
which completes the proof.
\end{proof}

By \eqref{eq:vbound}, we have $|E(s)|\leq C$ for $s\geq s_0$. By \eqref{eq:veq}, Lemma~\ref{lem:identity} can be applied to $v$. Let us estimate the last two terms in \eqref{eq:Eidentity}. Since $|\partial_{\nu_s}v|\leq M$, Lemma~\ref{lem:geometry} gives
\[
 \frac14\int_{\partial\Omega_s}|y\cdot\nu_s|\,|\partial_{\nu_s}v|^2\rho\dd S_y
 \leq CM^2e^{-s/2}\int_{\partial\Omega_s}|y|^2\rho\dd S_y\leq Ce^{-s/2}.
\]
In a convex domain this term has a good sign. Here we only use smallness, and this is why the convexity is not needed. Next, by \eqref{eq:support}, \eqref{eq:vbound} and Lemma~\ref{lem:OU}\,(iv), we have
\[
 \int_{\Omega_s}G^2\rho\dd y\leq(4\pi)^{N/2}M_1^2\,\gamma\bigl(\{|y|\geq\tfrac r2e^{s/2}\}\bigr)\leq C\exp\Bigl(-\frac{r^2}{32}e^s\Bigr)\leq Ce^{-s/2},
\]
and by the Young inequality,
\[
 \Bigl|\int_{\Omega_s}Gv_s\rho\dd y\Bigr|\leq\frac12\int_{\Omega_s}v_s^2\rho\dd y+\frac12\int_{\Omega_s}G^2\rho\dd y .
\]
Combining these estimates with \eqref{eq:Eidentity}, we obtain
\[
 E'(s)\leq-\frac12\int_{\Omega_s}v_s^2\rho\dd y+Ce^{-s/2}\qquad\text{for a.e. }s\geq s_0.
\]
Integrating this inequality over $(s_0,\infty)$ and using $|E|\leq C$, we deduce that
\begin{equation}\label{eq:dissipation}
 \int_{s_0}^\infty\int_{\Omega_s}v_s^2\rho\dd y\dd s<\infty.
\end{equation}

\subsection{The limit profile is zero}\label{subsec:vanish}
By \eqref{eq:dissipation}, there exists a sequence $s_j\to\infty$ such that
\begin{equation}\label{eq:seq}
 \int_{\Omega_{s_j}}v_s(y,s_j)^2\rho\dd y\to0\qquad\text{as }j\to\infty.
\end{equation}
By \eqref{eq:vbound}, the functions $v(\cdot,s_j)$ are bounded by $M$ and Lipschitz continuous in $\R^N$ with the constant $M$. Hence, by the Arzel\`a--Ascoli theorem, passing to a subsequence, we have
\begin{equation}\label{eq:convergence}
 v(\cdot,s_j)\to W\qquad\text{locally uniformly in }\R^N,
\end{equation}
where $W$ is a bounded Lipschitz continuous function. Let us show that $W$ satisfies the assumptions of Theorem~\ref{thm:liouville}.

\emph{The boundary condition.} Near $a=0$ the domain $\Omega$ has the form $\{x_N>\phi(x')\}$ with $\phi\in C^2$, $\phi(0)=0$ and $\nabla\phi(0)=0$. Then, in the ball of radius $r_0e^{s/2}$ with some $r_0>0$, the domain $\Omega_s$ has the form
\[
 \{y_N>\phi_s(y')\},\qquad\phi_s(y')=e^{s/2}\phi(e^{-s/2}y'),\qquad|\phi_s(y')|\leq Ce^{-s/2}|y'|^2 .
\]
Hence, every compact set $K\subset\HH$ is contained in $\Omega_{s_j}$ for large $j$, and every compact set $K\subset\{y_N<0\}$ does not intersect $\Omega_{s_j}$ for large $j$. In the second case $v(\cdot,s_j)=0$ on $K$. Therefore, $W=0$ in $\{y_N<0\}$ and, by continuity, $W=0$ on $\partial\HH$.

\emph{The equation.} Let $\psi\in C_c^\infty(\HH)$. For large $j$ we have $\supp\psi\subset\Omega_{s_j}$, and $G(\cdot,s_j)=0$ on $\supp\psi$ by \eqref{eq:support}. We multiply \eqref{eq:veq} by $\psi\rho$ and integrate by parts. Then, by \eqref{eq:Ldiv},
\[
 \int_{\HH}v_s(y,s_j)\psi\rho\dd y=\int_{\HH}\Bigl(v\,\Lap\psi-\beta v\psi+f(v)\psi\Bigr)(y,s_j)\,\rho\dd y.
\]
By the Cauchy--Schwarz inequality and \eqref{eq:seq}, the left-hand side tends to zero. Passing to the limit as $j\to\infty$ and using \eqref{eq:convergence}, we arrive at
\[
 \int_{\HH}\bigl(W\Lap\psi-\beta W\psi+f(W)\psi\bigr)\rho\dd y=0\qquad\text{for all }\psi\in C_c^\infty(\HH).
\]
Thus, $W$ is a bounded Lipschitz continuous solution of $\Lap W-\beta W+f(W)=0$ in $\mathcal D'(\HH)$, and the interior elliptic regularity gives $W\in C^2(\HH)$.

Consequently, $W\in C^2(\HH)\cap C(\overline\HH)\cap L^\infty(\HH)$ is a solution of \eqref{eq:elliptic}, and Theorem~\ref{thm:liouville} gives $W\equiv0$. Since $|v(\cdot,s_j)|\leq M$ and $\gamma$ is a probability measure, from \eqref{eq:convergence} and the dominated convergence theorem we deduce that
\begin{equation}\label{eq:gaussiansmall}
 \lim_{j\to\infty}\norm{v_a(s_j)}_2=0.
\end{equation}

\subsection{End of the proof of Theorem \ref{thm:main}}\label{subsec:conclusion}
The limit \eqref{eq:gaussiansmall} gives the smallness only at the center $a$. To estimate $u$ in a neighborhood of $a$, we apply Lemma~\ref{lem:decay} to $|v_b|$ for all $b$ close to $a$.

\emph{An inequality for $|v_b|$.} For $b\in B_{r/2}(a)$ we put $Z_b=|v_b|$ and $g_b=|G_b|$. Let us show that
\begin{equation}\label{eq:kato}
 \partial_sZ_b\leq\Lap Z_b-\beta Z_b+Z_b^p+g_b
 \quad\text{in }\mathcal D'(\R^N\times(s_0,\infty)).
\end{equation}
For $\epsilon>0$ let $\Phi_\epsilon(\xi)=\sqrt{\xi^2+\epsilon^2}-\epsilon$. Then $\Phi_\epsilon$ is convex, $|\Phi_\epsilon'|\leq1$ and $\Phi_\epsilon(0)=\Phi_\epsilon'(0)=0$. By \eqref{eq:veq}, in $\Omega_{b,s}$ we have
\[
 (\partial_s-\Lap)\Phi_\epsilon(v_b)=\Phi_\epsilon'(v_b)\bigl((v_b)_s-\Lap v_b\bigr)-\Phi_\epsilon''(v_b)|\nabla v_b|^2
 \leq\Phi_\epsilon'(v_b)\bigl(-\beta v_b+f(v_b)+G_b\bigr).
\]
Since $v_b=0$ on $\partial\Omega_{b,s}$, the function $\Phi_\epsilon(v_b)$ and its gradient are zero on $\partial\Omega_{b,s}$. Hence, the integration by parts with a test function gives no boundary terms, and the zero extension of $\Phi_\epsilon(v_b)$ satisfies the same inequality in $\mathcal D'(\R^N\times(s_0,\infty))$. Passing to the limit as $\epsilon\to0$, we obtain \eqref{eq:kato}.

By \eqref{eq:vbound} and \eqref{eq:support}, the function $Z_b$ is continuous in $\R^N\times[s_0,\infty)$ and
\begin{equation}\label{eq:Zg}
 0\leq Z_b\leq M,\qquad0\leq g_b\leq M_1,\qquad g_b(y,s)=0\quad\text{for }|y|<\tfrac r2e^{s/2}.
\end{equation}

\emph{Choice of $\sigma$ and $\delta$.} Let $\eta$, $\sigma_*$, $C$ and $h$ be the constants of Lemma~\ref{lem:decay} with $M$ from \eqref{eq:vbound}, $G_0=M_1$ and $\kappa=r/2$. By \eqref{eq:gaussiansmall}, we can fix $\sigma=s_j\geq\max\{\sigma_*,s_0\}$ such that $\norm{Z_a(\sigma)}_2\leq\eta/2$. Since the cut-off function is centered at $a$ for every $b$, we have
\[
 v_b(y,\sigma)=v_a\bigl(y+e^{\sigma/2}(b-a),\sigma\bigr),\qquad y\in\R^N.
\]
Indeed, both sides are equal to $\chi(x)e^{-\beta\sigma}u(x,T-e^{-\sigma})$ at the same point $x=b+e^{-\sigma/2}y$. Since $v_a(\cdot,\sigma)$ is Lipschitz continuous with the constant $M$, we get
\[
 \norm{Z_b(\sigma)}_2\leq\norm{Z_a(\sigma)}_2+Me^{\sigma/2}|b-a|\leq\eta\qquad\text{for }|b-a|<\delta,
\]
where $\delta\in(0,r/2)$ is such that $Me^{\sigma/2}\delta\leq\eta/2$.

\emph{Conclusion.} Let $|b-a|<\delta$. By \eqref{eq:kato}, \eqref{eq:Zg} and the choice of $\sigma$ and $\delta$, the function $Z_b$ satisfies all the assumptions of Lemma~\ref{lem:decay}. Hence,
\[
 Z_b(0,s)\leq Ce^{-\beta(s-\sigma)}\qquad\text{for all }s\geq\sigma+h,
\]
where $C$ does not depend on $b$. If $b\in\Omega\cap B_\delta(a)$, then $\chi(b)=1$ and $Z_b(0,s)=e^{-\beta s}|u(b,T-e^{-s})|$. Therefore,
\[
 |u(b,T-e^{-s})|=e^{\beta s}Z_b(0,s)\leq Ce^{\beta\sigma}\qquad\text{for all }b\in\Omega\cap B_\delta(a),\ s\geq\sigma+h.
\]
This is \eqref{eq:localbounded} with $t_0=T-e^{-(\sigma+h)}$. The proof of Theorem~\ref{thm:main} is complete. \qed

\subsection{Proof of Corollary \ref{cor:main}}\label{sec:proofii}

\begin{proof}[Proof of Corollary~\ref{cor:main}]
(i) The bound \eqref{eq:typeI} implies \eqref{eq:localI} at every $a\in\partial\Omega$. By Theorem~\ref{thm:main}, for every $a\in\partial\Omega$ there exist $\delta_a>0$, $t_a<T$ and $C_a<\infty$ such that $|u|\leq C_a$ in $(\Omega\cap B_{\delta_a}(a))\times(t_a,T)$. Since $\partial\Omega$ is compact, a finite number of balls $B_{\delta_{a_k}/2}(a_k)$, $k=1,\dots,K$, cover $\partial\Omega$. Let $d=\min_k\delta_{a_k}/2$. If $x\in\Omega$ and $\dist(x,\partial\Omega)<d$, then there exist $x'\in\partial\Omega$ with $|x-x'|<d$ and $k$ with $x'\in B_{\delta_{a_k}/2}(a_k)$, so that $|x-a_k|<\delta_{a_k}$. Hence, $|u(x,t)|\leq\max_kC_{a_k}$ for $t>\max_kt_{a_k}$. Since $u$ is bounded on $\Omega\times(0,\max_kt_{a_k}]$, we obtain \eqref{eq:strip}.

(ii) If \eqref{eq:localII} is not true for some $r>0$, then \eqref{eq:localI} holds at $a$, and Theorem~\ref{thm:main} gives $a\notin B(u)$, which is a contradiction. Next, applying \eqref{eq:localII} with $r=1/j$, we choose $t_j>\max\{t_{j-1},T-1/j\}$ such that
\[
 (T-t_j)^\beta\norm{u(t_j)}_{L^\infty(\Omega\cap B_{1/j}(a))}>2j,
\]
and then $x_j\in\Omega\cap B_{1/j}(a)$ such that $(T-t_j)^\beta|u(x_j,t_j)|>j$. Finally, since $\norm{u(t)}_{L^\infty(\Omega)}\geq\norm{u(t)}_{L^\infty(\Omega\cap B_r(a))}$, the bound \eqref{eq:typeI} does not hold, and the blow-up is of type~II.

(iii) Let $1<p<p_S$. Miura, Takahashi and Zhanpeisov \cite[Theorem~1.1]{MTZ} proved that every solution of \eqref{eq:problem} in a uniformly smooth domain, which blows up at a finite time $T$, satisfies the type~I bound \eqref{eq:typeI}, without any sign condition. Then \eqref{eq:strip} follows from part (i). The proof is complete.
\end{proof}

{\bf Declaration on the use of generative AI.}
The author used Claude (Anthropic) to check some mathematical arguments. All AI-assisted content was independently verified, and the author takes full responsibility for the manuscript.

\end{document}